\documentclass[11pt]{amsart}
\usepackage{latexsym}
\usepackage{amssymb}
\usepackage{amsmath}

\usepackage{enumerate}
\usepackage{xcolor}

\usepackage{amsfonts}

\newtheorem{theorem}{Theorem}[section]
\newtheorem{lemma}[theorem]{Lemma}
\newtheorem{proposition}[theorem]{Proposition}

\newtheorem{definition}[theorem]{Definition}

\newtheorem{remark}[theorem]{Remark}

\newcommand{\cl}[1]{\mathcal{#1}}
\newcommand{\bb}[1]{\mathbb{#1}}

\newcommand{\sca}[1]{\left\langle#1\right\rangle} %\sca{a,b}
\begin{document}
\title [Hyperreflexivity and tensor products]{Hyperreflexivity and tensor products}
\

\author{G. K. Eleftherakis}


\email{gelefth@math.upatras.gr}

\date{}

\begin{abstract} We investigate the behaviour of hyperreflexivity and complete hyperreflexivity under the formation of weak* closed spatial tensor products. We show that the tensor product of an abelian von Neumann algebra $\cl{M} $ and a hyperreflexive operator space $\cl {X}$  is hyperreflexive, with hyperreflexivity constant at most $k(\cl{X}) + 4. $ In the case where $\cl {M }$ is a separably acting maximal abelian selfadjoint algebra and $\cl {X}$  is a separably acting dual operator algebra, we establish the converse implication. Furthermore, we prove that the tensor product of an injective von Neumann algebra and a completely hyperreflexive operator space is completely hyperreflexive, and obtain an estimate for its complete hyperreflexivity constant. Finally, we construct an increasing sequence of hyperreflexive dual operator algebras with uniformly bounded hyperreflexivity constants whose union has a non-hyperreflexive weak* closure.
 \end{abstract}

\maketitle

\section{Introduction}\label{s_intro}

The notion of hyperreflexivity constitutes a quantitative strengthening of reflexivity and plays an important role in the study of operator algebras and operator spaces. While reflexivity provides a description of an operator algebra in terms of its invariant subspace lattice, hyperreflexivity establishes a quantitative relationship between the distance of an operator from the algebra and its action on the invariant subspaces of the algebra. Since the work of Arveson \cite{arv2}, considerable attention has been devoted to identifying classes of hyperreflexive operator algebras and obtaining estimates for their hyperreflexivity constants. Among the fundamental contributions in this direction are the characterization of hyperreflexivity in terms of decompositions of trace class operators into rank one operators and the sufficient condition established by Bercovici \cite{berc}, concerning operator algebras whose commutants contain two isometries with orthogonal ranges.

A natural question in the theory of hyperreflexive operator spaces is whether hyperreflexivity is preserved under standard constructions in operator algebra theory. In particular, the behaviour of hyperreflexivity under the formation of weak* closed spatial tensor products is of considerable interest. Closely related to this question is the notion of complete hyperreflexivity, which concerns the hyperreflexivity of the amplification of an operator space by the algebra of all bounded operators acting on an infinite dimensional separable Hilbert space. The purpose of the present paper is to investigate these questions in the context of tensor products involving von Neumann algebras, as well as to explore further connections between hyperreflexivity and Kadison's similarity problem.

We first consider tensor products of abelian von Neumann algebras with hyperreflexive operator spaces. We prove that if $\cl{M}$  is an abelian von Neumann algebra and $\cl{X}$ is a hyperreflexive operator space, then their weak* closed spatial tensor product is hyperreflexive, with hyperreflexivity constant bounded above by $k(\cl{X}) + 4.$  In particular, the estimate depends only on the hyperreflexivity constant of $\cl{X}$  and is independent of the representation of $\cl {M}.$  The proof combines an averaging argument involving the unitary groups of finite dimensional von Neumann algebras with approximation techniques based on finite partitions of the identity.

The converse implication does not hold for arbitrary abelian von Neumann algebras. Indeed, Bercovici's result implies that an infinite multiplicity ampliation of a dual operator space is hyperreflexive, even when the original space fails to be hyperreflexive. However, we show that the situation is different when the abelian von Neumann algebra is maximal abelian. More precisely, if $\cl M$  is a maximal abelian selfadjoint algebra and $\cl A$  is a dual operator algebra, both acting on separable Hilbert spaces, then $ \cl A$  is hyperreflexive if and only if their weak* closed spatial tensor product is hyperreflexive. Moreover, we obtain both upper and lower bounds for the hyperreflexivity constant of the tensor product in terms of that of $\cl A.$ Thus, tensoring with a maximal abelian selfadjoint algebra preserves, as well as reflects, hyperreflexivity.

We also investigate the role of finite dimensional reducing subspaces in recovering the hyperreflexivity of a tensor factor. Subsequently, we extend our investigation to tensor products involving injective von Neumann algebras. In this setting, we establish a permanence result for complete hyperreflexivity. The proof relies on the existence of conditional expectations, the slice map technique and the intersection description of weak* closed spatial tensor products provided by property $S_\sigma.$ This approach yields a quantitative estimate for the complete hyperreflexivity constant of the resulting operator space.

Another motivation for the present work arises from the close relationship between hyperreflexivity and Kadison's similarity problem. The latter asks whether every bounded homomorphism from a C*-algebra into the algebra of bounded operators on a Hilbert space is similar to a *-homomorphism. The connection between this longstanding problem and the hyperreflexivity of von Neumann algebras provides a framework in which questions concerning similarity can be reformulated as questions concerning the preservation of hyperreflexivity. A positive solution to Kadison’s similarity problem has recently been claimed in  \cite{OpenAI2026}, accompanied by a formalisation in Lean. However, to the best of our knowledge, no independent expert verification of the full proof has been published to date. Independently of the validity of the announced solution, the equivalent formulations of the similarity problem in terms of permanence properties of hyperreflexivity established in Section 4 are of interest in their own right. We emphasise that our proofs do not rely on the results announced in  \cite{OpenAI2026}. 

In our previous work with V. I. Paulsen  \cite{elepaul}, we introduced a hypothesis concerning the preservation of hyperreflexivity under the adjunction of an orthogonal projection to a hyperreflexive von Neumann algebra, and established its equivalence with a positive solution to Kadison's similarity problem. In the present paper, we introduce two further hypotheses. The first concerns the preservation of hyperreflexivity under the adjunction of a single rank one projection, whereas the second concerns its preservation under compression by projections belonging to the commutant of a hyperreflexive von Neumann algebra. We establish that each of these hypotheses is equivalent to a positive solution to Kadison's similarity problem. In particular, these results reduce the question of hyperreflexivity of von Neumann algebras to specific permanence properties involving relatively elementary operations.

Finally, we examine the behaviour of hyperreflexivity under increasing weak* limits. In \cite{elepaul}, it was claimed that the weak* closure of the union of an increasing sequence of hyperreflexive dual operator spaces with uniformly bounded hyperreflexivity constants is necessarily hyperreflexive. We show that this assertion does not hold in general, even in the case of dual operator algebras. More precisely, using a continuous maximal abelian selfadjoint algebra and a non-hyperreflexive dual operator algebra, we construct an increasing sequence of hyperreflexive dual operator algebras whose hyperreflexivity constants are uniformly bounded by $7$, while the weak* closure of their union is not hyperreflexive. This counterexample also illustrates a significant difference between the behaviour of hyperreflexivity under direct sums and its behaviour under increasing weak* limits.

The paper is organized as follows. In Section 2, we recall the basic definitions and preliminary results concerning hyperreflexivity and establish an estimate for the hyperreflexivity constant of a direct sum of hyperreflexive operator algebras. Section 3 is devoted to tensor products involving abelian and injective von Neumann algebras. In Section 4, we establish the equivalence of the two aforementioned hypotheses with a positive solution to Kadison's similarity problem. Finally, in Section 5, we present the counterexample concerning increasing sequences of hyperreflexive dual operator algebras.

\section {Hyperreflexivity}

%%%%%%%%%%%%%%%%%%%%%%%%%%%%%%%%%%%%%%%%%%

We begin by introducing somw notation. 
If $H$ is a Hilbert space, we write $ B(H)$ for the algebra of all bounded linear 
operators on $H$, let $I\in  B(H)$ be the identity operator, 
and denote by $\cl S_1(H)$ the trace class on $H$.
We write $\|S\|$ (resp. $\|S\|_1$) for the operator (resp. trace) norm of an 
element $S\in  B(H)$ (resp. $S\in \cl S_1(H)$). 
Weak*-closed operator subalgebras $\cl A\subseteq  B(H)$ will be 
referred to as \emph{dual operator algebras}.
Given Hilbert spaces $H$ and $K$, and dual operator algebras 
$\cl A\subseteq  B(H)$ and $\cl B\subseteq  B(K)$, 
we write $\cl A\bar\otimes\cl B$ for the weak* closed spatial tensor product; 
thus, $\cl A\bar\otimes\cl B\subseteq  B(H\otimes K)$ as a dual operator algebra. 
If $\cl  A\subseteq  B(H)$ we let 
$\cl A' = \{T\in  B(H) : TA = AT, A\in \cl A\}$ be the commutant of $\cl A.$ If $\cl X$  is an operator space,  
$$\cl X_\perp =\{S\in \cl S_1(H): {\rm tr}(SX)=0 \mbox{ for all } X\in \cl X\}$$ 
is  the preannihilator of $\cl X$. Given an operator $T,$ we denote $$r_{\cl X}(T)=\sup\{|\sca{T\xi, \eta}|: \|\xi\|=\|\eta\|=1,  \sca{X\xi, \eta}=0,\;\;\forall X\in \cl X\}.$$
If $\cl A\subseteq  B(H)$ is a unital dual operator algebra , 
we let 
$${\rm Lat}(\cl A) = \{L\in  B(H) : \mbox{ projection with } L^{\perp}AL = 0 \mbox{ for all } A\in \cl A\}$$
be the invariant subspace lattice of $\cl A$
(we have used the shorthand $L^{\perp} = I - L$). 
For $T \in  B(H)$, we can prove that 
$$r_{\cl A}(T)=\sup\{\|L^{\perp} T L\|: L \in {\rm Lat}(\cl A)\}.$$

\begin{definition} 
\rm 
An operator space $\cl X\subseteq  B(H)$ is called 
\emph{hyperreflexive} if there exists $k>0$ such that 
$$d(T, \cl X)\le k r_{\cl X}(T) \mbox{ for all } T\in  B(H).$$
\end{definition}

Given an  operator space $\cl X\subseteq  B(H)$, set 
$$k(\cl X) := \sup_{T\notin \cl X}\frac{d(T, \cl X)}{r_{\cl X}(T)};$$ 
we call $k(\cl X)$ \emph{the hyperreflexivity constant} of $\cl X$.
It is clear that $k(\cl X) < \infty$ precisely when $\cl X$ is hyperreflexive. 
Every hyperreflexive operator space is necessarily reflexive in the sense of 
Halmos \cite{halmos}; in particular, $\cl X$ is weak*-closed
(weak*-closed concrete operator algebras will be subsequently referred to as 
\emph{dual} operator algebras). 

If $k(\cl X\bar \otimes B(\ell^2))<\infty$ we call $\cl X$ is completely hyperreflexive and we denote $$k_c(\cl X)=k(\cl X\bar \otimes B(\ell^2)).$$

We will use the following two fundamental results regarding
hyperreflexive algebras; the first is a characterisation of hyperreflexivity in terms
of rank-one preannihilators by W. Arveson, and the second  follows from a well-known sufficient condition due to H. Bercovici. 

\begin{theorem}\label{ah} \cite{arv}  Let $\cl X\subseteq  B(H)$ be a dual operator space. Then $k(\cl X)\le k$ if and only if, for all $S\in \cl X_\perp$ and $\epsilon>0,$ there exists a sequence $(R_n)_{n\in \bb{N}}\subseteq \cl X_{\perp}$
of rank one operators  such that 
$S=\sum_{n=1}^{\infty} R_n$ and $$\sum_{n=1}^{\infty} \|R_n\|_1\le (k+\epsilon) \|S\|_1.$$
\end{theorem}

\begin{theorem}\label{111} 
Let $H, K$ be Hilbert spaces with $K$ be infinite dimensional, and let $\cl X\subseteq  B(H)$ be a dual operator space. Then $k(\bb C I_K \otimes \cl X)\le 3.$
\end{theorem}

\begin{proof} Set $\cl D = I_K\bar \otimes \cl X$; 
we have that $ B(K)\bar \otimes I_H \subseteq \cl D'$.
Hence $\cl D'$ contains two isometries with orthogonal ranges.
By \cite{berc},  $k(\cl D)\le 3$.
\end{proof}

\begin{lemma}\label{222} 
Let $\cl  X_n$ be a hyperreflexive  operator space, $n\in \bb N$,
such that $\sup_{n\in \bb{N}} k(\cl X_n)<\infty$ and $\cl X=\sum_{n\in \bb N}\oplus \cl  X_n.$ Then 
 $\cl X$ is hyperreflexive and   $$k(\cl X)  \le  \sup_{n\in \bb{N}} k(\cl X_n)+ 4.$$
\end{lemma}

\begin{proof} 
Suppose that $\cl X_n\subseteq  B(H_n)$, $n\in \bb{N}$, and set $H :=  \oplus_{n\in \bb{N}} H_n.$ 
Let $S\in \cl X^\perp, \;\;\|S\|_1=1$  and $\epsilon>0.$ Write $S=(S_{i,j})_{i,j}.$ We denote $$\Delta(S)=S_{1,1}\oplus S_{2,2}\oplus
\dots \ \mbox{ and } \ S_0=S-\Delta(S).$$
Observe that $S_{i,i}\in \cl X_i^\perp , i\in \bb N.$ Thus there exist rank one operators $(R_n^i)_n\subseteq (\cl X_i)_\perp$ such that 
$$S_{i,i}=\sum_{n=1}^\infty R_n^i 
\ \mbox{ and } \ \sum_{n=1}^\infty \|R_n^i\|_1\le (k(\cl X_i)+\epsilon)\|S_{i,i}\|_1.$$
Write $$\tilde R_n^i=0\oplus 0\oplus...0\oplus R_n^i\oplus 0 \dots, $$ 
where the operator $R_n^i$ occupies the $i$-th position in the direct sum, 
and note that $\tilde R_n^i\in \cl  X_\perp.$
We have that $$\Delta(S)=\sum_{n=1}^\infty \sum_{i=1}^\infty \tilde R_i^n $$ 
and $$\sum_{i=1}^\infty \sum_{n=1}^\infty \|\tilde R_i^n \|_1\le \sup_{i\in \bb{N}} (k(\cl X_i)+\epsilon)\sum_{l=1}^\infty \|S_{l,l}\|_1=\sup_{i\in \bb{N}} (k(\cl X_i)+\epsilon) \|\Delta(S)\|_1.$$

Let 
$\cl B :=\oplus_{n\in \bb{N}} \cl B(H_n)$.  
The algebra $\cl B$ has an abelian commutant. Hence  by \cite{dale},  we have $k(\cl B)\le 2.$
Since 
$${\rm tr}(S_0 X)=0 \ \mbox{ for all } X\in \cl B,$$ 
there exist rank one operators $(L_n)_n\subseteq \cl B_\perp$ such that $$S_0=\sum_{n=1}^\infty L_n,  \;\;\sum_{n=1}^\infty \|L_n\|_1\le (2+\epsilon)\|S_0\|_1.$$
Observe that $L_n\in \cl X_\perp$ for all $n\in \bb{N}$. 
Now, $$S=\sum_{i=1}^\infty \sum_{n=1}^\infty \tilde R_i^n+\sum_{m=1}^\infty L_m,\;\;\tilde R_i^n, L_m\in \cl X_\perp$$
and 
$$\sum_{i=1}^\infty \sum_{n=1}^\infty \|\tilde R_i^n\|_1+\sum_{m=1}^\infty\| L_m\|_1\le \sup_{i\in \bb{N}} (k(\cl X_i)+\epsilon)\|\Delta(S)\|_1+(2+\epsilon)\|S_0\|_1.$$
Since $\|\Delta(S)\|_1\le \|S\|_1$ we have that $\|S_0\|_1\le 2\|S\|_1.$
Thus, $$ \sum_{i=1}^\infty \sum_{n=1}^\infty \|\tilde R_i^n\|_1+\sum_{m=1}^\infty\| L_m\|_1\le  \sup_{i} k(\cl X_i)+ \epsilon+2(2+\epsilon)=$$$$\sup_ik(\cl X_i)+4+3\epsilon.$$
Theorem \ref{ah} now implies that $k(\cl X)\le   \sup_{n\in \bb{N}} k(\cl X_n)+4.$
\end{proof}

\section{Tensoring with von Neumann algebras}

We fix an abelian von Neumann algebra $\cl M\subseteq B(K),$ a hyperreflexive operator space $\cl X\subseteq B(H)$ and denote $\cl S=\cl M\bar \otimes \cl X.$ We are going to prove that $k(\cl S)\le k(\cl X)+4.$ We also fix an operator $T\in B(K\otimes H)$  and we denote $\delta=r_{\cl S}(T).$ 

\begin{lemma}\label{0021}
There exists $T_0\in \cl N=\cl M\bar \otimes B(H)$ such that 
$$\|T-T_0\|\le 4 \delta,\;\;r_{\cl S}(T_0)\le \delta.$$
\end{lemma}
\begin{proof} Let $P\in \cl N'$ be a projection.  We consider $$T=\left(\begin{array}{clr}T_{11} & T_{12}\\ T_{21} & T_{22} \end{array}\right), \;\;\;T=\left(\begin{array}{clr} I & 0\\ 0 & 0\end{array}\right)$$ with respect to the decomposition 
$$K\otimes H=Ran P\oplus Ran P^\perp.$$
Then 
\begin{equation}\label{1111} \|TP-PT\|=\|\left(\begin{array}{clr} 0 & T_{12}\\ T_{21} & 0\end{array}\right)\|=\max\{\|PTP^\perp\|, \| P^\perp TP\|\|\}\le \delta .
\end{equation}
Let $D\in \cl N'$ be an operator such that $0\le D\le I.$ We have that 
$$D=\int_{[0,1]}\lambda dE_\lambda$$ where $E$ is the spectral measure of $D$ defined on the Borel subsets of $[0,1].$ 

Let $$Q_{k,n}=E([\frac{k}{n}, 1]),\;\;1\le k\le n,$$
and $$D_n=\frac{1}{n}\sum_{k=1}^nQ_{k,n}.$$
Then $$\|D-D_n\|\le \frac{1}{n}.$$
By inequality (\ref{1111}) $$\|[T, D_n]\|\le \frac{1}{n}\sum_{k=1}^n\|[T, Q_{k_n}]\|\le \delta.$$
Since $$\|\cdot\|-\lim_n D_n=D,$$ we have that 
\begin{equation}\label{2222} \|TD-DT\| \le \delta .
\end{equation}
If $D=D^*\in \cl N', \|D\|\le 1, \;\;B=\frac{D+I}{2}$ we have that 
$$\|TD-DT\|=\|T(2B-I)-(2B-I)T\|=2\|TB-BT\|.$$
By inequality (\ref{2222}) we have that 
$$\|TD-DT\|\le 2 \delta.$$
 If $$U=D_1+iD_2\in \cl N'$$ is a unitary with 
$$D_1=\frac{U+U^*}{2}, \;\;D_2=\frac{U-U^*}{2i}$$
 we have that 
$$\|TU-UT\|\le \|TD_1-D_1T\|+\|TD_2-D_2T\|\le 4 \delta.$$
Therefore 
\begin{equation}\label{333} \|T-UTU^*\| \le 4\delta .
\end{equation}
The von Neumann algebra  $\cl N'$ is of type I.  Therefore there exists an increasing net of unital  finite dimensional von Neumann algebras $(\cl F_\lambda)$ such that $$\cl N'=\overline{\cup_{\lambda} \cl F_{\lambda}}^{w^*}.$$
If $u(\cl F_\lambda)$ is the unitary group of $\cl F_\lambda$ we denote 
$$R_\lambda=\int_{u(\cl F_\lambda)}UTU^*d\mu_\lambda,$$
where $\mu_\lambda$ is the normalized Haar measure of the compact group $u(\cl F_\lambda).$
The operator $R_\lambda$ has the following properties:

(i) If $V\in u(\cl F_\lambda)$ then by the invariance of the Haar measure we have that 
$$VR_\lambda V^*=\int_{u(\cl F_\lambda)}VUTU^*V^*d\mu_\lambda=\int_{u(\cl F_\lambda)}(VU)T(VU)^*d\mu_\lambda=R_\lambda.$$
Thus $R_\lambda\in \cl (F_\lambda)'$ for all $\lambda .$ 

(ii) By inequality (\ref{333}) we have that 
$$\|T-R_\lambda\|= \|\int_{u(\cl F_\lambda)}T-UTU^*d\mu_\lambda\|\le \int_{u(\cl F_\lambda)}\|T-UTU^*\|d\mu_\lambda\le 4\delta .$$

(iii) If $\xi, \eta$ are unit vectors such that $$\sca{S\xi, \eta}=0, \;\;\forall \;S\in \cl S$$ we have that
 $$|\sca{R_\lambda\xi, \eta}|=|\int \sca{UTU^*\xi, \eta}d\mu_\lambda| \le \int| \sca{UTU^*\xi, \eta}|d\mu_\lambda\le r_{\cl S}(UTU^*)$$ Thus $$r_\cl S(R_\lambda)\le \delta . $$

(iv) For all $\lambda,$ we have that $$\|R_\lambda\|\le \int \|UTU^*\|d\mu _\lambda=\|T\|.$$

 Passing to a subnet if necessary we may assume that $$T_0=w^*-\lim_\lambda R_\lambda \in \cl N.$$
Since  $\|T-R_\lambda\|\le 4 \delta$ for all $\lambda$ then $$\|T-T_0\|\le 4 \delta.$$
If  $\xi, \eta$ are unit vectors such that $$\sca{S\xi, \eta}=0, \;\;\forall \;S\in \cl S$$ we have that 
$$|\sca{T_0\xi, \eta}|=\lim_\lambda |\sca{R_\lambda \xi, \eta}|\le \limsup_\lambda r_\cl S(R_\lambda)\le \delta . $$
Thus $$r_{\cl S}(T_0)\le \delta.$$
\end{proof}

\begin{lemma}\label{0022} Let $\cl P=\{P_1,...,P_n\}\subseteq \cl M$ be a finite partition of the identity and let  $e_i\in P_i (K)$ be a unit vector for all $i.$ Let $T_0$ be the operator from Lemma \ref{0021} and set  
$$T_i=(\omega_{e_i, e_i}\otimes Id)(T_0)\in B(H),$$ 
where $$\omega_{e_i, e_i}(X)=\sca{Xe_i, e_i}, X\in B(K).$$ Then $r_\cl X(T_i)\le \delta.$

\end{lemma}
\begin{proof} Suppose that $\xi, \eta \in H$ are unit vectors such that 
$$\sca{X\xi, \eta}=0, \;\;\forall X \;\in \cl X.$$ 
For all $A\in \cl M, X\in \cl X,$ we have that 
$$\sca{(A\otimes X)(e_i\otimes \xi), e_i\otimes \eta}=\sca{Ae_i, e_i}\sca{X\xi, \eta}=0.$$
We conclude that $$\sca{S(e_i\otimes \xi), e_i\otimes \eta}=0,\;\;\forall \; S\in \cl S.$$
Thus $$|\sca{T_i\xi, \eta}|=|\sca{T_0(e_i\otimes \xi), e_i\otimes \eta}|\le r_{\cl S}(T_0)\le \delta.$$
Thus $r_\cl X(T_i)\le \delta.$

\end{proof}

By Lemma \ref{0022} we have that $$d(T_i, \cl X)\le k(\cl X)r_{\cl X}(T_i)\le k(\cl X)\delta.$$
Thus for every $\epsilon>0$ there exists $X_i\in \cl X$ such that 
$$\|T_i-X_i\|\le k(\cl X)\delta +\epsilon.$$ For every partition $$\cl P=\{P_1,...,P_n\}\subseteq \cl M$$ 
we denote 
$$T_{\cl P}=\sum_{i=1}^nP_i\otimes T_i, \;\;S_{\cl P}=\sum_{i=1}^nP_i\otimes X_i$$
Since the $P_i$ are mutually orthogonal, 

$$\|T_{\cl P}-S_{\cl P}\|=\|\sum_{i=1}^nP_i\otimes (T_i-X_i)\|=\max_i{\|T_i-X_i\|}\le k(\cl X)\delta +\epsilon.$$
Direct the set of all finite partitions by refinement and denote 
$$\Phi_{\cl P}: \cl M\to \cl M, \;\;A\to \sum_{i=1}^n\sca{Ae_i, e_i}P_i.$$

Since $\cl M$ is abelian, every element of $\cl M$ can be approximated in norm by finite linear combinations of mutually orthogonal projections in $\cl M.$ Since $$\Phi_{\cl P}(P)=P, \;\;\forall \;P\in \cl P$$ we have that 
$$\|\cdot\|-\lim_{\cl P}\Phi_\cl P(A)=A,\;\;\forall \;A\in \cl M.$$
Thus if $\omega \in B(H)_*$ we have that 
$$\|\cdot\|-\lim_{\cl P}(Id\otimes \omega )(T_{\cl P})=\|\cdot\|-\lim_{\cl P}(Id\otimes \omega)((\Phi_{\cl P}\otimes Id)(T_0))=$$$$(Id\otimes \omega)(T_0).$$
Hence, for all $\rho\in B(K)_*,\;\;\; \omega\in B(H)_*:$
$$(\rho\otimes \omega)(T_{\cl P})=\rho((Id\otimes \omega)(T_{\cl P}))\to \rho((Id\otimes \omega)(T_{0}))=(\rho\otimes \omega)(T_{0}).$$
  Since the net $(T_{\cl P})_{\cl P}$ is uniformly bounded and the linear span of the elementary normal functionals $\rho\otimes \omega$ where  $\rho\in B(K)_*,\;\;\; \omega\in B(H)_*$ is norm dense in $B(K\otimes H)_*,$ we conclude that 
$$T_0=w^*-\lim_{\cl P}T_{\cl P}.$$

Also 
$$\|S_{\cl P}\|\le \|S_{\cl P}-T_{\cl P}\|+\|T_{\cl P}\|\le k(\cl X)\delta +\epsilon +\|T_{\cl P}\|.$$
Since $$\|T_i\|\le \|T_0\|\Rightarrow \|T_{\cl P}\|\le \|T_0\| .$$
Thus for every $\cl P,$ $$\|S_{\cl P}\|\le  k(\cl X)\delta +\epsilon +\|T_{0}\|.$$
We may assume that $$w^*-\lim_{\cl P}S_{\cl P}=S_0\in \cl S.$$
If $\xi, \eta \in K\otimes H$ are unit vectors we have that
$$|\sca{(T_0-S_0)\xi, \eta}|=\lim_{\cl P}|\sca{(T_{\cl P}-S_{\cl P})\xi, \eta}| \le k(\cl X)\delta+\epsilon .$$
Thus $$\|T_0-S_0\|\le k(\cl X)\delta+\epsilon.$$

Now we have that 
$$d(T, \cl S)\le \|T-T_0\|+d(T_0, \cl S)\le 4\delta +k(\cl X)\delta+\epsilon=(k(\cl X)+4)r_{\cl S}(T)+\epsilon.$$
Since $\epsilon>0$ is arbitrary, we have that $$k(\cl S)\le k(\cl X)+4.$$

 We have proved the following theorem:

\begin{theorem}\label{1-kok} Let $\cl M\subseteq B(K)$  be an abelian von Neumann algebra and $\cl X\subseteq B(H)$
 be a hyperreflexive operator space. Then the space $\cl M\bar \otimes \cl X$ is hyperreflexive and $$k(\cl M\bar \otimes \cl X)\le k(\cl X)+4.$$
\end{theorem}

\begin{remark} The converse of Theorem \ref{1-kok}  does not hold. If $\cl X$ is a non-hyperreflexive dual operator space then $\bb C I_K\bar \otimes \cl X$ is hyperreflexive for every infinite dimentional Hilbert space $K.$
\end{remark}

In the following Lemma, we fix a  separable Hilbert space $H$ and $\cl A\subseteq \cl B(H)$ a dual operator algebra.
Let $\cl M$ be a maximal abelian selfadjoint algebra (masa) acting on $L^2(\Omega, \mu)$ with respect to a Borel  measure $\mu$.  It contains operators $M_f, f\in L^\infty(\Omega,\mu),$ where $$M_f(g)=fg, \;\;\forall g\in L^2(\Omega, \mu).$$
Consider the space of essentially bounded weakly measurable operator valued functions: $$\cl D=L^\infty (\Omega, \cl B(H)). $$
and the *-isomorphism $$\theta: \cl M\bar  \otimes \cl B(H)\to  \cl D,$$
such that $$\theta(M_f\otimes T)(t)=f(t)T, \;\;0\le t\le 1.$$
For a proof of this fact see section 2.7.5 in \cite{bm}.

\begin{lemma}\label{l_rcomp}
Let $\cl M$ be a separably acting masa, $H$ be a separable Hilbert space and 
$\cl A\subseteq \cl B(H)$ be a unital dual operator algebra. Then 
$$r_{\cl M\bar \otimes \cl A}(I\otimes T)\le r_{\cl A}(T), \ \ \ T\in \cl B(H).$$
\end{lemma}

\begin{proof}
If $L\in {\rm Lat} (\cl M\bar \otimes \cl A )\subseteq {\rm Lat}(\cl M\otimes \bb C)\subseteq \cl M\bar \otimes \cl B(H)$ then  $$L^\perp (I\otimes X)L=0. $$ 
There exists a countable weak* dence set $$\{X_n: n\in \bb N\} \subseteq Ball(\cl A).$$
Since $L^\perp (I\otimes X_n)L=0 $ there exists a set $\Omega_n\subseteq \Omega$ whose complement has measure $0$ such that $$\theta(L^\perp)(t)\theta(I\otimes X_n)(t) \theta(L)(t)=0\;\;, t\in \Omega_n. $$
Define $$\Omega_0=\cap_{n=1}^\infty \Omega_n.$$  Then we have that 
 $$\theta(L^\perp)(t)\theta(I\otimes X)(t) \theta(L)(t)=0\Rightarrow$$$$ \theta(L)(t)^\perp X \theta(L)(t)=0,\;\;\forall  t\in \Omega_0, \;\;X\in Ball(A). $$
So $$\theta(L)(t)\in {\rm Lat} ( \cl A), \;\;t\in \Omega_0.$$

 Thus for every $T\in \cl B(H),$ we obtain that  $$\|\theta(L)^\perp(t) T\theta(L)(t)\|\le r_{\cl A}(T),  \;\;t\in \Omega_0$$ $$\|\theta(L^\perp)(t)\theta(I\otimes T)(t)\theta(L)(t)\|\le r_{\cl A}(T),  \;\;t\in \Omega_0.$$
Taking the supremum over all $t\in \Omega_0$ we have that $$\|L^\perp (I\otimes T)L\|\le r_{\cl A}(T)\Rightarrow $$
\begin{equation} \label{x}
r_{\cl M\bar \otimes \cl A}(I\otimes T)\le r_{\cl A}(T), \ \ \ T\in \cl B(H).\end{equation}
\end{proof}

\begin{theorem}\label{00000} 
Let  $\cl M$ be a maximal abelian selfadjoint algebra (masa) acting on the separable Hilbert space $K $ and $\cl A$ be a  unital dual operator algebra  acting on a separable Hilbert space $H$. The following are equivalent: 
\begin{itemize}
\item[(i)] $\cl A$ is hyperreflexive; 

\item[(ii)] The algebra $ \cl M \bar \otimes \cl A$ is hyperreflexive. 

\end{itemize}
Under the above assumptions $k(\cl A)\le k(\cl M\bar \otimes \cl A)\le k(\cl A)+4.$ 
\end{theorem}

\begin{proof}  
Clearly (i) implies (ii) by Theorem \ref{1-kok}).  
Assume now that  $ \cl M \bar \otimes \cl A$ is hyperreflexive.  

Let $\omega: \cl M\to \bb C$ be a normal state of $\cl M.$  We define 
$\sigma: \cl M\bar \otimes  B(H)\to   B(H), $ by  
$$\sigma (M_f\otimes X)=\omega(M_ f)X,  \ \ \ X\in  B(H).$$ 
 Observe that  
$$\sigma(I \otimes  \cl A)=\sigma( \cl M \bar \otimes \cl A) = \cl A.$$

Let $T\in  B(H)$ and $ X\in \cl A. $ Since $T=\sigma(I\otimes T), X=\sigma(I\otimes X)$ we have that 
$$\|T-X\|=\|\sigma(I\otimes T-I\otimes X)\|.$$
 Assume that  $k$ is the hyperreflexivity constant of $\cl M\bar \otimes \cl A .$  We have that  
\begin{align*}
d(T, \cl A)
& =  d(I\otimes T, \bb C\otimes \cl A)=d(\sigma(I\otimes T),\sigma(\cl M\bar \otimes \cl A) )\\
&   \le
d(I\otimes T,\cl M\bar \otimes \cl A) \le k\cdot  r_{\cl M\bar \otimes \cl  A }(I\otimes T).
\end{align*}
By Lemma \ref{l_rcomp}, 
$$d(T, \cl A)\le k r_{\cl M\bar \otimes \cl A }(I\otimes T)\le k r_{\cl A}(T).$$ 
Thus, $k(\cl A)\le k(\cl M\bar \otimes \cl A).$
\end{proof}

\begin{remark}\label{elti} 
\rm 
If $\cl A$ is a completely hyperreflexive dual operator algebra and $\cl M$ is an arbitrary masa,  then $\cl M\bar \otimes \cl A$ is completely hyperreflexive. This follows from Theorem 6.6  in \cite{elt}.
\end{remark}

\begin{remark}\em{

The qualitative equivalence established in Theorem \ref{00000} 
can also be deduced from Hadwin's more general result
on the hyperreflexivity of direct integrals
\cite[Theorem~6.16(4)]{Hadwin}.
However, our approach provides a substantially sharper
estimate for the hyperreflexivity constant of the tensor
product.

To make this comparison explicit, let
\[
\mathcal S=\mathcal M\overline{\otimes}\mathcal A
\quad\text{and}\quad
\mathcal N=\mathcal M\overline{\otimes}B(H).
\]
Since $\mathcal M$ is a separably acting masa,
$\mathcal N$ can be identified with the algebra of
decomposable operators, while $\mathcal S$ can be regarded
as the direct integral of the constant family of operator
algebras $\mathcal A$.

By \cite[Theorem~3.8]{Hadwin}, the relative
hyperreflexivity constant of $\mathcal S$ in
$\mathcal N$ satisfies
\[
k(\mathcal S,\mathcal N)=k(\mathcal A).
\]
Furthermore, by \cite[Proposition~6.15]{Hadwin},
we have
\[
k(\mathcal N)\leq 4.
\]
Applying Hadwin's transitivity theorem for relative
hyperreflexivity \cite[Theorem~2.6(2)]{Hadwin},
we obtain
\begin{align*}
k(\mathcal S)
&\leq
(1+k(\mathcal S,\mathcal N))
(1+k(\mathcal N))-1\\
&\leq (1+k(\mathcal A))(1+4)-1\\
&=5k(\mathcal A)+4.
\end{align*}
Consequently, the estimate obtained from Hadwin's
results is
\[
k(\mathcal M\overline{\otimes}\mathcal A)
\leq 5k(\mathcal A)+4.
\]
In contrast, Theorem~3.3 of the present paper yields
the sharper estimate
\[
k(\mathcal M\overline{\otimes}\mathcal A)
\leq k(\mathcal A)+4.
\]

Thus, our approach reduces the coefficient of
$k(\mathcal A)$ from $5$ to $1$, while leaving the
additive term unchanged. 

Moreover, the estimate established in Theorem~3.3
is valid in a considerably broader setting: the
von Neumann algebra $\mathcal M$ is merely assumed
to be abelian, the second tensor factor is allowed
to be an arbitrary hyperreflexive operator space,
and no separability assumptions are imposed on the
underlying Hilbert spaces.

Hence, Theorem~3.3 provides both a substantial
quantitative improvement of the estimate derived
from Hadwin's results and an extension of the
permanence property beyond the separably acting
masa setting.
}
\end{remark}

\begin{proposition} \label{3-kok} Let $\cl A\subseteq B(H)$ be a von Neumann algebra  and $P\in B(K)$ be an orthogonal projection of rank $1\le n<\infty.$ If the algebra $\{P\}''\bar \otimes \cl A$ is hyperreflexive, then $\cl A$ is hyperreflexive. Moreover  
$$k(\cl A)\le 4nk(  \{P\}''\bar\otimes \cl A  ).$$ 
\end{proposition}
\begin{proof}  Denote $$\cl M=\{P\}''\bar \otimes \cl A=(P\otimes \cl A)\oplus (P^\perp\otimes \cl A).$$
If $T \in B(H), X=(P\otimes A_1)+P^\perp \otimes A_2, A_1, A_2 \in \cl A,$ 
then 
$$\|P\otimes T-X\|=\max\{\|P\otimes (T-A_1)\|, \|P^\perp \otimes A_2\|\}\ge \|T-A_1\|.$$
Thus $$d(P\otimes T, \cl M)\ge d(T, \cl A).$$
On the other hand  for every $\epsilon>0$ there exists $A\in \cl A$ such that 
$$d(T, \cl  A)+\epsilon\ge \|T-A\|=\|P\otimes T-P\otimes A\|.$$
Since $P\otimes A\in \cl M$ we have $$d(T, \cl  A)+\epsilon\ge d (P\otimes T, \cl M).$$
Therefore   $$d(T, \cl  A)=d(P\otimes T, \cl M).$$
We have $$K\otimes H=(P(K)\otimes H)\oplus (P^\perp (K)\otimes H).$$
If $Q\in \cl M'$ then $$Q=\left(\begin{array}{clr} Q_{11} & Q_{12}\\ Q_{21}& Q_{22} \end{array}\right)$$
 with respect to the above decomposition of Hilbert spaces. Since $P\otimes I\in \cl M$ we have $(P\otimes I)Q=Q(P\otimes I).$ But 
  $$P\otimes I=\left(\begin{array}{clr} I & 0\\ 0& 0 \end{array}\right).$$ Thus 
$$\left(\begin{array}{clr} Q_{11} & 0\\ Q_{21}& 0 \end{array}\right)\left(\begin{array}{clr} Q_{11} & Q_{12}\\0& 0 \end{array}\right)\Rightarrow Q=\left(\begin{array}{clr} Q_{11} & 0\\ 0 & Q_{22} \end{array}\right).$$
We set $Q_1=Q_{11}, Q_2=Q_{22}.$ 

If $A\in \cl A$ then $P\otimes A\in \cl M,$ thus $$(P\otimes A)Q=Q(P\otimes A).$$ 
Restricting this equality to $P(K)\otimes H$ we obtain 
$$Q_1(I_{P(K)}\otimes A)=(I_{P(K)}\otimes A)Q_1.$$
Since $dim(P(K))=n$ we can identify  $P(K)\otimes  H$ with $H^{(n)}.$  Under this identification we write $$Q_1=(q_{i,j})_{1\le i,j\le n},\;\;q_{i,j}\in B(H).$$
We now have $$(q_{i,j}A)_{i,j}=(Aq_{i,j})_{i,j}.$$
Thus, $$q_{i,j}A=Aq_{i,j},\;\;\forall A\in \cl A. $$ We conclude that $$q_{i,j}\in \cl A'\Rightarrow Q_1\in M_n(\cl A').$$

In what follows for $X, Y$ operators we write $[X, Y]=XY-YX.$
We have that $$\|Q^\perp (P\otimes T)Q\|=\|Q_1^\perp(I \otimes T )Q_1]\|\le \|[I \otimes T, Q_1]\|=\|([T, q_{i,j}])_{i,j}\|.$$

\textbf{Claim:} If $X \in \cl A'$ then $$\|[T, X]\|\le 4\|X\| r_{\cl A}(T).$$

\textbf{Proof of the claim:}  If $R\in \cl A'$ is a projection we have that 
$$\|[T, R]\|\le \max\{\|R^\perp TR\| , \|RTR^\perp\|\}\le  r_{\cl A}(T).$$
If $S\in \cl A', S=S^*, \|S\|\le 1,$ then 
$$S=-I+\int_{[-1,1]}E_S(t, 1])dt$$  where $E_S$ is the spectral meausre of $S.$
 So $$[T,S]=[T, -I+\int_{[-1,1]}E_S(t, 1])dt]=\int_{[-1,1]}[T, E_S((t,1])]dt.$$  
Thus $$\|[T,S]\|\le \int_{[-1,1]}\|[T, E_S((t,1])]\|dt\le \int_{[-1,1]}r_{\cl A(T)}dt=2r_{\cl A}(T).$$

If $$X\in \cl A',\;\; \|X\|\le 1,\;\;X=S+iR, \;\;S=\frac{X+X^*}{2},\;\;R=\frac{X-X^*}{2i}.,$$
We have that $$\|S\|,\|R\|\le \|X\|\le 1. $$
Thus $$\|[T, X]\|\le \|[T, S\|+\|[T, R]\|\le 4 r_{\cl A}(T).$$
This proves the claim. 

Since $\|q_{i,j}\| \le 1$ we have $$\| [I \otimes T, Q_1] \| \le n \max_{i,j}\|([T, q_{i,j}]\|\le 4nr_{\cl A}(T).$$
We have $$r_{\cl M}(P\otimes T)=\sup_{Q\in pr(\cl M')}\|Q^\perp (P\otimes T)Q\|,$$
and $$\|Q^\perp (P\otimes T)Q\|=\|Q_1^\perp (I\otimes T)Q_1\|\le \|[I\otimes T, Q_1]\|\le 4nr_{\cl A}(T).$$
Thus $$r_\cl M(P\otimes T)\le 4nr_{\cl A}(T).$$ Therefore 
$$d(T,\cl A)\le d(P\otimes T, \cl M)\le k(\cl M)r_\cl M(P\otimes T)\le 4nk(\cl M)r_{\cl A}(T).$$ 
Thus, $$k(\cl A)\le 4nk( \cl M).$$ 

\end{proof}

\begin{remark} If $P$ in the above proposition is a rank one projection, the $Q_1\in \cl A'$ and thus $r_{\cl M}(P\otimes T)=r_{\cl A}(T)$ and therefore the sharper estimate holds: $k(\cl A)\le k(\cl M).$
\end{remark}

\begin{theorem}\label{4-kok} Let $\cl M\subseteq B(H)$ be an injective von Neumann algebra and $\cl X\subseteq B(K)$ be a completely hyperreflexive operator space. Then $\cl M \bar \otimes \cl X$ is completely hyperreflexive and $k_c(\cl M\bar \otimes \cl X)\le k_c(\cl X)+8.$ 
\end{theorem}
\begin{proof}  We denote $$\cl U=\cl M\bar \otimes B(K), \;\;\cl V=B(H)\bar \otimes \cl X,\;\;\;\cl W=\cl M\bar \otimes \cl X.$$
Since $\cl M$ has property $S_\sigma$ then $\cl W=\cl U\cap \cl V.$
Let $$E:  B(H\otimes K)\to \cl U$$ be a conditional expectation map with respect to $\cl U.$ 

\textbf{Claim:} There exists $E_0: B(H)\to \cl M$ such that $$E(X\otimes I_K)=E_0(X)\otimes I_K, \;\;\forall X\in B(H).$$
The map $E_0$ is  a conditional expectation onto $\cl M.$ 

\textbf{Proof of the claim} Fix $B\in B(K).$ Then $I_H\otimes B\in \cl M\bar \otimes B(K).$ By Tomiyama's theorem, $E$ satisfies the bimodule property: 
$$E(X\otimes I_K)(I_H\otimes B)=E((X\otimes I_K)(I_H\otimes B))=$$$$E(X\otimes B)=E((I_H\otimes B)(X\otimes I_K))=(I_H\otimes B)E(X\otimes I_K).$$
Thus $$E(X\otimes I_K)\in (\bb CI_H\bar \otimes B(K))'=B(H)\bar \otimes \bb CI_K.$$
But $E(X\otimes I_K)\in \cl M\bar \otimes B(K).$ Thus $$E(X\otimes I_K)\in \cl M\bar \otimes \bb CI_K.$$
Consequently, there exists $E_0(X)\in \cl M$ such that $E(X\otimes I_K)=E_0(X)\otimes I_K, \;\;\forall X\in B(H).$ 
On the other hand,  $E_0$ is a projection onto $\cl M.$ Indeed, if $A\in \cl M$ then 
$$E_0(A)\otimes I_K=E(A\otimes I_K)=A\otimes I_K\Rightarrow E_0(A)=A.$$

Moreovere $$\|E_0(X)\|=\|E_0(X)\otimes I_K\|=\|E(X\otimes I_K)\|\le \|X\otimes I_K\|=\|X\|.$$
Since $E_0(I_H)=I_H$ we have that $\|E_0\|=1.$
Thus  $E_0$ is  a conditional expectation map with respect to $\cl M.$ 

\textbf{Claim:} $E(\cl V)\subseteq \cl W.$

\textbf{Proof of the claim.} Let $T\in \cl V.$ 

\textbf{Step 1} If $P \in B(K)$ is a finite rank projection, $\omega\in B(H)_*$ then $$PR_\omega(E(T))P=R_{\omega\circ E_0}((I_H\otimes P)T(I_H\otimes P)),$$ where $R_\omega(X\otimes Y)=\omega(X)Y.$

\textbf{Proof of step 1}: Since $P$ has finite rank $$(I_H\otimes P)T(I_H\otimes P)=\sum_{i=1}^m A_i\otimes B_i, \;\;A_i\in B(H), \;\;B_i\in P(B(K))P.$$
Thus $$(I_H\otimes P)E(T)(I_H\otimes P)= E((I_H\otimes P)T(I_H\otimes P))=$$$$E(\sum_{i=1}^m A_i\otimes B_i)=\sum_{i=1}^m E_0(A_i)\otimes B_i.$$
Therefore $$PR_\omega(E(T))P=R_\omega((I_H\otimes P)E(T)(I_H\otimes P))=R_\omega(\sum_{i=1}^m E_0(A_i)\otimes B_i)=$$$$\sum_{i=1}^m \omega(E_0(A_i))B_i=(\omega\circ E_0)(\sum_{i=1}^m A_i\otimes B_i)=R_{\omega\circ E_0}((I_H\otimes P)T(I_H\otimes P)).$$

\textbf{Step 2} If $f=\omega\circ E_0,$ $$R_\omega(E(T))=R_f(T)=R_{\omega\circ E_0}(T).$$

\textbf{Proof of step 2}: We consider the net $(P_\alpha)$ of all finite rank projections on $K.$ Then 
$$SOT-\lim_{\alpha}P_{\alpha}=I_K.$$
If $\xi \in K$ and  $B \in B(K)$ we have that 
$$\|P_\alpha BP_\alpha\xi- B\xi\|\le \|P_\alpha BP_\alpha\xi -P_\alpha B\xi \|+\|(P_\alpha B\xi-B\xi \|\le $$
$$\|B\|\|P_\alpha(\xi)-\xi\|+ \|(P_\alpha B \xi -B\xi\|\to 0.$$
Thus,  by step 1, $R_\omega(E(T))=R_f(T).$

\textbf{Step 3} We have that $$R_f(T)\in \cl X.$$

\textbf{Proof of step 3}: Let $\phi$ be  in the preannihilator  of $\cl X.$ Then 
$$\phi(R_f(T))=f(L_\phi (T)),$$ where $L_f(X\otimes Y)=f(Y)X.$
Assume that $$T=w^*-\lim _\lambda \sum_{i=1}^{m_\lambda}A_i^\lambda \otimes X_i^\lambda\in \overline{B(H)\otimes \cl X}^{w^*}.$$
Since $$L_\phi(T_\lambda)=\sum_{i=1}^{m_\lambda}\phi(X_i^\lambda)A_i^\lambda=0$$
then $$L_\phi(T)=0\Rightarrow \phi(R_f(T))=0\Rightarrow R_f(T)\in \cl X.$$

\textbf{Step 4} We have that $$E(T)\in B(H)\bar \otimes \cl X.$$

\textbf{Proof of step 4}: By steps 2,3 we have that $R_\omega(E(T))\in \cl X.$ But 
$$B(H)\bar \otimes \cl X=\{S \in B(H\otimes K): R_\omega(S)\in \cl X, \forall \;\;\omega\in B(H)_*\}.$$
Thus, $E(T)\in B(H)\bar \otimes \cl X.$

\textbf{Step 5}   $E(\cl V)\subseteq \cl W,$ and thus the claim holds.

\textbf{Proof of step 5}: We have that $$E(T)\in (\cl M\bar \otimes B(K))\cap(B(H)\bar \otimes X)=\cl M \bar \otimes \cl X=\cl W.$$ 

Let $T\in B(H\otimes K).$ By the proof of Theorem 9.6 in \cite{dav} we have that 
$$\|T-E(T)\|\le 2d(T, \cl U.)$$
If $S\in \cl V,$ by the claim $E(S)\in \cl W,$ thus 
$$d(T, \cl W)\le \|T-E(S)\|\le \|T-E(T)\|+\|E(T)-E(S)\|\le 2d(T, \cl U)+d(T, \cl V.)$$
Since $\cl U$  is an injective von Neumann algebra we have $k(\cl U)\le 4,$ and thus  
$$d(T, \cl V)\le k_c(\cl X)r_{\cl V}(T)\le k_c(\cl X)r_{\cl W}(T), $$
$$d(T, \cl U)\le 4r_{\cl U}(T)\le 4r_{\cl W}(T).$$ 
Thus $$d(T, \cl W)\le (k_c(\cl X)+8)r_{\cl W}(T).$$
We have shown that $$k(\cl M\bar \otimes \cl X)\le k_c(\cl X)+8.$$
Since $\cl M\bar \otimes B(\ell^2)$ is injective von Neumann algebra, by the same argument we have that  $$k(\cl M\bar \otimes B(\ell^2)\bar \otimes \cl X)\le k_c(\cl X)+8.$$
Thus  $$k_c(\cl M\bar \otimes \cl X)\le k_c(\cl X)+8.$$
\end{proof}

\section{Connection with the similarity problem}

We say that a $C^*$-algebra $\mathcal{A}$ has the
similarity property (SP) if, for every bounded
homomorphism $\pi:\mathcal{A}\to B(K)$, there exists
an invertible operator $S\in B(K)$ such that the map
$A\mapsto S^{-1}\pi(A)S$ is a $*$-homomorphism.
The question of whether every $C^*$-algebra has
the similarity property is known as Kadison's
similarity problem (KSP). It is known that KSP
has a positive solution if and only if every
separably acting von Neumann algebra is
hyperreflexive.

As mentioned in the Introduction, a positive
solution to KSP has recently been claimed in
\cite{OpenAI2026}. The results of the present
section are independent of this claimed solution
and concern the relationship between KSP and
certain permanence properties of hyperreflexivity.
 In \cite{elepaul} we introduced the following hypothesis: 

\textbf{EP, hypothesis:} For every hyperreflexive von Neumann algebra $\cl M\subseteq B(H)$ and   every projection $Q\in B(H)$ the algebra $\cl M\vee \{Q\}''$ is hyperreflexive.
We proved that the KSP problem has positice solution if and only if EP hypothesis is true.

We now introduce two further hypotheses.

\medskip
\noindent
\textbf{Hypothesis E1.}
For every separably acting hyperreflexive
von Neumann algebra $\mathcal{M}\subseteq B(H)$
and every rank-one orthogonal projection
$Q\in B(H)$, the von Neumann algebra
$\mathcal{M}\vee\{Q\}''$ is hyperreflexive.

\medskip
\noindent
\textbf{Hypothesis E2.}
For every separably acting hyperreflexive
von Neumann algebra $\mathcal{M}\subseteq B(H)$
and every orthogonal projection
$Q\in\mathcal{M}'$, the von Neumann algebra
$\mathcal{M}Q\subseteq B(Q(H))$ is hyperreflexive.

We shall establish that each of Hypotheses E1 and E2 is equivalent to a positive solution to Kadison’s similarity problem.

\begin{theorem}\label{kok-e1} The following statements are equivalent:

(i) Every  von Neumann algebra is hyperreflexive.

(ii) E1 hypothesis holds 
\end{theorem} 
\begin{proof}  If  every  von Neumann algebra is  hyperreflexive then E1 hypothesis holds . For the converse we assume E1 hypothesis is true and we let $\cl M\subseteq B(K)$ be a von Neumann algebra, with $K$ a separable Hilbert space,, $(f_k)_k$ orthonormal basis of $K$ and $(e_k)_k$  the usual orthonormal basis of $\ell^2.$.  We denote
$$\cl A= \cl M\bar \otimes B(\ell^2)\bar\otimes \bb C I_{\ell^2}\subseteq B(K\otimes \ell^2\otimes \ell^2),$$
$$H_1=K\otimes \ell^2\otimes [e_1]^\perp, \;\;H_0=K\otimes \ell^2\otimes [e_1].$$ By Theorem \ref{111} the algebra $\cl A$ is hyperreflexive..  We define 
$$\xi=\sum_{k=1}^\infty \sum_{j+1}^\infty \frac {1}{2^{k+j}}f_k\otimes e_{2^k 3^j}\otimes e_j.$$
Observe that by the uniqueness of prime factorization the integers $2^k 3^j$ are pairwise distinct as $(k,j)$ varies on $\bb N\times \bb N.$
We claim that $$H_1=\overline{\cl A\xi}.$$

Indeed, if $k,m\ge 1, j\ge 2,$  $$T=I_K\otimes E_{m,2^kj^3}\otimes  I_{\ell^2}\in \cl A,$$ 
where $E_{p,q}$ is the operator given by $$E_{p,q}(e_r)=\delta_{qr}e_p, \;\;p,q\in \bb N.$$
Then $$T\xi=\frac{1}{2^{k+j} }f_k\otimes e_m\otimes e_j.$$
We conclude that $f_k\otimes e_m \otimes e_j\in \cl A\xi$ and thus $H_1=\overline{\cl A\xi}.$ So the claim holds.

Let $Q$ the projection onto the span of $\xi$ and $\cl N=\cl A\vee \{Q\}''.$  By our hypothesis $\cl N$ is hyperreflexive. By resscaling $\xi,$ may assume that $\|\xi\|=1.$ Then 
$$Q(x)=\sca{x, \xi}\xi.$$ Thus, for all $$X, Y\in \cl A, z\in H,$$
$$XQY^*z=X(\sca{Y^*z, \xi}\xi)=\sca{z, Y\xi}X\xi.$$
So $$(X\xi)\otimes (Y\xi)^*=XQY^*\in \cl N.$$
Since $H_1=\overline{\cl A\xi},$ we conclude that every rank one operator of $B(H_1) $ belongs to $\cl N. $ Thus $$0\oplus B(H_1)\subseteq \cl N.$$

Let $\cl D=\cl M\bar \otimes B(\ell^2).$ Thus $\cl A=\cl D\bar \otimes \bb CI_{\ell^2}.$
We consider the unitary $$U: K\otimes \ell^2\to H_0,\;\;U(x)=x\otimes e_1.$$
For every $D\in \cl D$ that $$(D\otimes I_{\ell^2} ) U(x)=UD(x),$$
thus $$(\cl D\otimes  \bb C I)|_{H_0}=U\cl DU^*.$$
Therefore $$\cl A=\{UDU^*\oplus (D\otimes I_{[e_1]^\perp}): D \in \cl D\}$$
Since $0\oplus B(H_1)\subseteq \cl N$ and for all $D\in \cl D,$
$$UDU^*\oplus 0=(UDU^*\oplus (D\otimes I_{[e_1]^\perp})-(0\oplus (D\otimes I_{[e_1]^\perp})\in \cl N.$$
It follows that $$U\cl DU^*\oplus B(H_1)\subseteq \cl N.$$
Clearly, $$\cl A\subseteq U\cl DU^*\oplus B(H_1),$$
Thus $$\cl N=\cl A\vee \{Q\}''= U\cl DU^* \oplus B(H_1).$$ Since $\cl N$ is hyperreflexive, $\cl D$ is hyperreflexive and thus  $\cl M$ is hyperreflexive.
\end{proof}
\begin{theorem}\label{kok-e2} The following statements are equivalent:

(i) Every  von Neumann algebra is hyperreflexive.

(ii) E2 hypothesis hlolds. 
\end{theorem} 
\begin{proof} It suffices to prove that E2  hypothesis implies E1. So, assume that E2 holds and $\cl A\subseteq B(H)$ is a hyperreflexive von Neumann algebra, $\xi \in H, Q=\xi \otimes \xi^*.$  It suffices to prove that $\cl A\vee \{Q\}''$ is hyperreflexive. Let $P$ the projection onto $\overline{\cl A\xi}.$ This projection is in $\cl A'.$
Thus, by our assumption,  $\cl AP^\perp$ is hyperreflexive. 
We denote $\cl N=\cl A\vee \{Q\}''.$ With respect to the decomposition $$H=P(H)\oplus P^\perp(H),$$ 
if $Z\in \cl A,$  then $Z=Z_1\oplus Z_2.$ Also $Q=Q_1\oplus 0.$
 So $$\cl N\subseteq B(P(H))\oplus \cl AP^\perp.$$
If $X, Y\in \cl A$ then $XQY^*=(X\xi)\otimes (Y\xi)^*\in \cl N.$ Therefore $\cl N$ contains all rank one operators of $B(P(H)). $ Thus $$B(P(H))\oplus 0\subseteq \cl N.$$ 
 If $Z\in \cl A,$ with $  Z_1, Z_2$ as above the 
$$(Z_1\oplus Z_2)-(Z_1 \oplus 0)=(0\oplus Z_2)\in \cl N.$$ Thus $$0\oplus \cl AP^\perp \subseteq \cl N.$$

Thus  $\cl N=\cl A\vee \{Q\}''=B(P(H))\oplus \cl AP^\perp $ is hyperreflexive. 
\end{proof}

\section{A counterexample}

 In Lemma 2.1 of our paper \cite{elepaul}, we claimed that if
$X_i\subseteq X_{i+1}$ are dual operator spaces
with hyperreflexivity constants $k(X_i)$ satisfying
$\sup_i k(X_i)<\infty$, then the space
$X=\overline{\bigcup_i X_i}^{w^*}$ is hyperreflexive.
In the present section we provide a counterexample
showing that, under the same hypotheses, the space
$X$ need not be hyperreflexive.

The error in Lemma 2.1 of [7] does not affect the results of that paper, since the lemma is used only in the proof of Lemma 2.2. In the latter proof, however, one can instead use the fact that, for every dual operator space $\cl X,$$$k_c(\cl X)=\sup_{n\in\mathbb N}k(M_n(\cl X))$$ which was established in \cite {dale}.

\begin{lemma}\label{3333} Let $H$ be  a Hilbert space and $P\in \cl B(H)$ be a projection, such that $dim(P(H))=\infty, dim(P(H)^\perp)=\infty$ and $\cl A$ be a dual operator algebra acting on a separable Hilbert space. Then the algebra $\cl D=\{P\}''\bar \otimes \cl A$ is hyperreflexive and $k(\cl D)\le 7.$ 
\end{lemma}
\begin{proof}  We have that 
$$\cl D=(\bb C P\bar \otimes \cl A)\oplus (\bb C P^\perp \otimes \cl A).$$
By Theorem 2.3,  $$k(\bb C P\bar \otimes \cl A)\le 3,\;\;\; k(\bb C P^\perp \bar \otimes \cl A)\le 3.$$
Thus by Lemma 2.4, $k(\cl D)\le 7.$
\end{proof}

\begin{lemma}\label{4444} Let $H$ be a Hilbert space and let $P_1,\dots,P_n\in \cl B(H)$ be commuting projections, $\cl B=\{P_1,...,P_n\}''$ and let  $\cl A$ be a dual operator algebra acting on a separable Hilbert space. We also assume that  every non-zero projection of $\cl B$ is of infinite dimention. Then the algebra $\cl D=\cl B\bar \otimes \cl A$ is hyperreflexive and 
$k(\cl D)\le 7.$ 
\end{lemma}
\begin{proof} Since $\cl B$ is a finite dimensional abelian von Neumann algebra of finite dimention, we choose non-zero minimal projections of $\cl B,$ say $Q_1,...,Q_m$ such that $I=\sum_{i=1}^mQ_i.$ Thus 
$$\cl B=\sum_{i=1}^m \oplus \bb CQ_i.$$ In the algebra 
$$\cl D=\sum_{i=1}^m \oplus (\bb CQ_i\bar \otimes \cl A)$$ every $Q_i$ has infinite rank. Hence by Theorem \ref{111}  ,  $k(\bb CQ_i\bar \otimes \cl A)\le 3.$ 
Thus, by Lemma \ref{222},  $k(\cl D)\le 3+4=7. $
\end{proof}

The following result is rather unexpected: 

\begin{theorem}\label{5555} Let $\cl A$ be a separably acting non-hyperreflexive dual operator algebra and $\cl M $ be a continuous separably acting masa.
 Then there exists an increasing sequence of dual operator algebras $(\cl D_n)_{n\in \bb N}$ such that $k(\cl D_n)\le 7$ for all $n$ and $ \cl M\bar \otimes \cl A=\overline{\cup_{n=1}^\infty \cl D_n}^{w^*} $ and 
$k(\cl M\bar \otimes \cl A)=\infty.$
\end{theorem}
\begin{proof}  Let $\cl M$ be a continuous masa. There exists a sequence of projections $(P_i)_{ i\in \bb N}$ such that 
$$\cl M=\{P_i: i\in \bb N\}''.$$
For each $n\in \bb N,$ define the algebras 
$$\cl D_n=\{P_1,...,P_n\}''\bar \otimes \cl A,\;\;n\in \bb N.$$
By Lemma \ref{4444} we have that 
$$k(\cl D_n)\le 7, \ \ \ n\in \bb{N}.$$
Since $\cl A$ is not hyperreflexive,  Theorem \ref{00000} implies that 
$k(\cl M\bar \otimes \cl A)=\infty.$
\end{proof}

\textbf{Acknowledgements} The author would like to thank Ivan Todorov for fruitful discussions on the subject of this paper. The author acknowledges the use of ChatGPT (OpenAI) as a supplementary research tool for exploring mathematical ideas, identifying potential gaps in proofs, and improving the exposition of the manuscript. The author has independently verified the mathematical arguments and takes full responsibility for the correctness and originality of the results presented in this paper.
%%%%%%%%%%%%%%%%%%%%%%%%%%%%%%%%%%%%

%%%%%%%%%%%%%%%%%%%%%
%%%%%%%%%%%%%%%

%%%%%%%%%%%%%%%%%%%%
%%%%%%%%%

\end{document}